\documentclass[twoside]{amsart}

\usepackage{a4}
\usepackage[toc,page]{appendix}
\usepackage{amsmath}
\usepackage{amssymb}
\usepackage{amscd}
\usepackage{amsfonts}
\usepackage{amsthm}
\usepackage{array}
\usepackage[english]{babel}
\usepackage{booktabs}
\IfFileExists{bbm.sty}{\usepackage{bbm}}{}
\usepackage{bm}
\usepackage{blkarray}
\usepackage{bmpsize}
\usepackage{cancel}
\usepackage[font=footnotesize]{caption}
\usepackage{color}
\usepackage{enumerate}
\usepackage{enumitem}
\IfFileExists{extarrows.sty}{\usepackage{extarrows}}{}
\usepackage{graphicx}
\usepackage[driverfallback=dvipdfm, colorlinks=true, citecolor=magenta]{hyperref}
\usepackage[capitalise]{cleveref}
\usepackage{indentfirst}
\usepackage[modulo,right,pagewise]{lineno}
\usepackage[scr=boondox]{mathalfa}
\IfFileExists{mathdots.sty}{\usepackage{mathdots}}{}
\usepackage{mathrsfs}
\usepackage{mathtools}
\IfFileExists{mathabx.sty}{\usepackage{mathabx}}{}
\usepackage{multirow}
\IfFileExists{siunitx.sty}{\usepackage{siunitx}}{}
\IfFileExists{thmtools.sty}{\usepackage{thmtools}}{}
\usepackage{tikz}
\usepackage{tikz-cd}
\usetikzlibrary{fadings}
\usetikzlibrary{patterns}
\usetikzlibrary{shadows.blur}
\usetikzlibrary{shapes}

\usepackage{verbatim}

\usepackage{tabularx}

\newtheorem{theorem}{Theorem}[section]

\newtheorem{proposition}[theorem]{Proposition}
\newtheorem{corollary}[theorem]{Corollary}

\newtheorem{lemma}[theorem]{Lemma}
\theoremstyle{definition}

\newtheorem{remark}[theorem]{Remark}

\numberwithin{equation}{section}
\numberwithin{theorem}{section}

\DeclareMathOperator{\Lc}{\mathcal{L}}

\DeclareMathOperator{\Pc}{\mathcal{P}}

\DeclareMathOperator{\Sc}{\mathcal{S}}

\DeclareMathOperator{\Nb}{\mathbb{N}}
\DeclareMathOperator{\Pb}{\mathbb{P}}
\DeclareMathOperator{\Rb}{\mathbb{R}}

\DeclareMathOperator{\Zb}{\mathbb{Z}}

\DeclareMathOperator{\aL}{\mathfrak{a}}

\newcommand{\abs}[1]{\left|#1\right|}

\newcommand{\norm}[1]{\left\|#1\right\|}

\newcommand{\frakn}{\mathfrak{n}}

\newcommand{\fraku}{\mathfrak{u}}

\renewcommand{\epsilon}{\varepsilon}

\begin{document}

\title[Growth of relative Morse peripheral subgroups]{Growth of relative Morse peripheral subgroups}
\author{Tianqi Wang}
\address{Department of Mathematics, Yale University, New Haven, CT, USA}
\email{tq.wang@yale.edu}
\thanks{}
\date{\today}

\begin{abstract}
    We prove that peripheral subgroups of relatively Morse groups have pure exponential growth with respect to any scalar Cartan length defined by a linear form positive on the limit cone of the group. This answers a question of Kim--Oh \cite{kim-oh.globalshadow} about their global shadow lemma. The key tool is the hyperbolicity of the  scalar Cartan metrics of relatively Morse groups, established in joint work with Reyes \cite{reyes2026regularity}.
\end{abstract}

\maketitle

\section{Introduction}

Relatively Anosov and relatively Morse subgroups of semisimple Lie groups provide higher-rank analogues of geometrically finite groups in rank one \cite{kapovich2018relativizing,zhu2022relatively}. It is therefore natural to study Patterson--Sullivan measures for these groups and their relation to orbit growth and the geometry of limit sets. Kim--Oh \cite[Theorem~1.4]{kim-oh.globalshadow} proved a global shadow estimate for Patterson--Sullivan measures associated to relatively Morse groups. Their estimate is uniform for shadows centered along geodesic rays in a Gromov model, including centers arbitrarily deep inside cusp horoballs. The contribution of each cusp depends on the growth of its peripheral subgroup, for which their counting estimate has an exponential term and a possible polynomial factor \cite[Proposition~5.2]{kim-oh.globalshadow}. They ask immediately after \cite[Theorem~1.4]{kim-oh.globalshadow} whether the relatively Morse hypothesis forces the polynomial factor in the shadow estimate to be trivial. In this paper, we give an affirmative answer to this question.

Let $\mathsf{G}$ be a connected semisimple real algebraic group without compact factors, let $\mathsf{K}<\mathsf{G}$ be a maximal compact subgroup, and fix a Cartan decomposition $\mathsf{G}=\mathsf{K}\exp(\aL^+)\mathsf{K}$, where $\aL^+$ is a closed positive Weyl chamber in a Cartan subspace $\aL$. We denote by $\mu:\mathsf{G}\to\aL^+$ the Cartan projection. Let $\Delta$ be the set of simple restricted roots and let $\iota$ be the opposition involution, that is, $\mu(g^{-1})=\iota\mu(g)$ for any $g\in \mathsf{G}$. We fix a nonempty subset $\theta\subset\Delta$ such that $\iota\theta=\theta$. Set \[\mu_\theta=p_\theta\circ\mu \quad \text{and} \quad \aL_\theta=\bigcap_{\alpha\in\Delta\setminus\theta}\ker\alpha~,\] where $p_\theta:\aL\to\aL_\theta$ is the orthogonal projection. We identify any linear form $\psi\in\aL_\theta^*$ as an element in $\aL^*$ by precomposing $p_\theta$. Then $\psi(\mu(g))=\psi(\mu_\theta(g))$ for any $g\in\mathsf{G}$.

Let $\Gamma<\mathsf{G}$ be a discrete subgroup hyperbolic relative to a finite collection $\Pc$ of finitely generated infinite subgroups. We assume that $(\Gamma,\Pc)$ is non-elementary. The limit cone $\Lc_\Gamma\subset\aL^+$ is the asymptotic cone of $\mu(\Gamma)$, that is, the set of all limits of sequences $t_n\mu(\gamma_n)$ with $\gamma_n\in\Gamma$ and $t_n>0$ converging to zero. A linear form $\psi\in\aL_\theta^*$ is positive on $\Lc_\Gamma\setminus\{0\}$ if $\psi(v)>0$ for every nonzero $v\in\Lc_\Gamma$.

For positive functions $f$ and $g$, we write $f\asymp g$ if $C^{-1}g\leqslant f\leqslant Cg$ for some constant $C\geqslant1$. For growth estimates in a parameter $T$, we require these inequalities for all sufficiently large $T$. Our main theorem is the following.

\begin{theorem}\label{theorem: peripheral counting}
    Suppose that $\Gamma<\mathsf{G}$ is $\theta$-Morse relative to $\Pc$ and $\psi\in\aL_\theta^*$ is positive on $\Lc_\Gamma\setminus\{0\}$. Then for every $P\in\Pc$,
    \[\#\{p\in P:\psi(\mu(p))\leqslant T\} \asymp e^{\delta_\psi(P)T}~,\]
    where $\delta_\psi(P)$ is the $\psi$-critical exponent of $P$.
\end{theorem}

\begin{remark}
    In the notation of \cite[Proposition~5.2]{kim-oh.globalshadow}, the theorem gives $a_\psi(P)=0$. In particular, the symmetric form $\bar\psi=(\psi+\psi\circ\iota)/2$ has $a_{\bar\psi}(P)=0$.
\end{remark}

\subsection*{Outline of the proof}

The main tool in the proof is the almost ultrametric property of peripheral subgroups of relatively Morse groups. In joint work with Reyes \cite[Theorem~D]{reyes2026regularity}, we proved that symmetric proper scalar Cartan metrics on relatively Morse groups are hyperbolic and give rise to roughly geodesic Gromov models. A lemma from another unpublished joint work with Reyes (see \cite[Lemma~1.2]{wang2026morse}) states that peripheral orbits in such models are almost ultrametric. Applying these results to the symmetric linear form $\bar\psi=(\psi+\psi\circ\iota)/2$ and using \cite[Proposition~4.3]{kim-oh.globalshadow}, we obtain that

\begin{lemma}\label{lemma: peripheral ultrametric}
    Suppose that $\Gamma<\mathsf{G}$ is $\theta$-Morse relative to $\Pc$ and $\psi\in\aL_\theta^*$ is positive on $\Lc_\Gamma\setminus\{0\}$. Then for every $P\in\Pc$, there exists a constant $C\geqslant0$ such that \[\psi(\mu(\gamma\eta))\leqslant\max\{\psi(\mu(\gamma)),\psi(\mu(\eta))\}+C \quad \text{for any }\gamma,\eta\in P~.\]
\end{lemma}

For a fixed $P\in\Pc$, we may assume up to reduction that $P$ is a cocompact lattice in a subgroup $\mathsf{H}=\mathsf{L}\ltimes \mathsf{U}< \mathsf{G}$, where $\mathsf{L}$ is compact and $\mathsf{U}$ is connected and unipotent \cite[Section~4.4, Theorem~4.4(2)]{canary2025patterson}. Then the almost ultrametric property also holds on $\mathsf{U}$ (see \Cref{section: unipotent subgroups} for details).
Let $\fraku$ be the Lie algebra of $\mathsf{U}$, and let $\ell$ be a Lebesgue measure on $\fraku$. By \cite[Proposition~2.3(5)]{canary2025patterson}, we can choose a function $R_\psi:\fraku\to(0,\infty)$ which is a finite product of real powers of positive rational functions and satisfies
\[R_\psi(Y)\asymp \exp\bigl(\psi(\mu(\exp Y))\bigr) \quad \text{for any } Y\in\fraku~.\]
In particular, by \Cref{lemma: peripheral ultrametric}, $R_\psi$ ``looks coarsely like an $\ell^\infty$-norm'' on $\fraku$ and a sublevel set $\Sc(T) = \{Y\in\fraku:R_\psi(Y)\leqslant T\}$ is quasi-convex and ``looks coarsely like a parallelepiped''. We then prove the following estimate.

\begin{proposition}\label{proposition: peripheral volume}
    Suppose that $\Gamma<\mathsf{G}$ is $\theta$-Morse relative to $\Pc$ and $\psi\in\aL_\theta^*$ is positive on $\Lc_\Gamma\setminus\{0\}$. Then for each $P\in\Pc$, there exists $r>0$ such that \[\ell\bigl(\{Y\in\fraku:R_\psi(Y)\leqslant T\}\bigr)\asymp T^r~.\]
\end{proposition}

Finally, by the same lattice comparison as in the proof of
\cite[Proposition~5.2]{kim-oh.globalshadow},
\Cref{proposition: peripheral volume} implies
\[\#\{p\in P:\psi(\mu(p))\leqslant T\}\asymp e^{rT}~.\]
Since the critical exponent equals the exponential growth rate
of the counting function, we have $r=\delta_\psi(P)$.
This completes the proof of \Cref{theorem: peripheral counting}.

\subsection*{Acknowledgments}

The author would like to thank Hee Oh, who encouraged him to write this paper, and Dongryul Kim for helpful discussion and comments on the first draft.

\subsection*{Tool Use}

The author initially proved \Cref{theorem: peripheral counting} for abelian peripheral subgroups. The extension to the general case relies on \Cref{lemma: exponential addition}. An AI tool was used to suggest this lemma and a proof using the Baker--Campbell--Hausdorff formula.
The author's proof presented here uses the universal property of free nilpotent Lie algebras. The author also used AI to assist with proofreading.

\section{The unipotent subgroup and the rational function}\label{section: unipotent subgroups}

Throughout the paper, we assume that $\Gamma<\mathsf{G}$ is $\theta$-Morse relative to $\Pc$ and that $\psi\in\aL_\theta^*$ is positive on $\Lc_\Gamma\setminus\{0\}$. We fix $P\in\Pc$.

We recall the following two standard estimates for the Cartan projection from \cite{kim-oh.globalshadow}.

\begin{lemma}[{\cite[Lemma~2.1]{kim-oh.globalshadow}}]\label{lemma: compact Cartan}
    For every compact subset $B\subset\mathsf{G}$, there exists $C_B\geqslant0$ such that
    \begin{equation}\label{eq: compact Cartan}
        \norm{\mu(b_1gb_2)-\mu(g)}\leqslant C_B \quad \text{for all } g\in\mathsf{G},\ b_1,b_2\in B.
    \end{equation}
\end{lemma}

\begin{lemma}[{\cite[Proposition~4.3]{kim-oh.globalshadow}}]\label{lemma: peripheral asymmetry}
There exists $C\geqslant0$ such that
\[
\norm{\mu_\theta(\gamma)-\iota\mu_\theta(\gamma)}\leqslant C \quad \text{for all } \gamma\in P.
\]
In particular, $\abs{\psi(\mu(\gamma^{-1}))-\psi(\mu(\gamma))}$ is uniformly for $\gamma\in P$.
\end{lemma}

Since $\Gamma$ is relatively $\theta$-Morse, it is relatively $\theta$-Anosov (see \cite[Theorem~8.3]{kapovich2018relativizing} and \cite[Proposition~4.4, Proposition~13.4]{zhu2022relatively}). Following the reduction in \cite[Section~4.4]{canary2025patterson}, \cite[Theorem~4.4(2)]{canary2025patterson} gives a closed subgroup $\mathsf{H}<\mathsf{G}$ with finitely many connected components such that $P$ is a cocompact lattice in $\mathsf{H}=\mathsf{L}\ltimes\mathsf{U}$, where $\mathsf{L}$ is compact and $\mathsf{U}$ is connected and unipotent.

\begin{lemma}\label{lemma: group maximal}
    There exists $C\geqslant0$ such that for all $u,v\in\mathsf{U}$,
    \begin{equation}\label{eq: group maximal}
        \psi(\mu(uv))\leqslant\max\{\psi(\mu(u)),\psi(\mu(v))\}+C,
    \end{equation}
    \begin{equation}\label{eq: inverse Cartan}
        \abs{\psi(\mu(u^{-1}))-\psi(\mu(u))}\leqslant C.
    \end{equation}
\end{lemma}

\begin{proof}
    Choose a compact symmetric set $B\subset\mathsf{H}$ which contains the identity and such that $\mathsf{H}=BP=PB$. Write $u=b_1\gamma$ and $v=\eta b_2$ with $b_1,b_2\in B$ and $\gamma,\eta\in P$. Since $uv=b_1\gamma\eta b_2$, \eqref{eq: group maximal} follows from \Cref{lemma: peripheral ultrametric,lemma: compact Cartan}. Similarly, \eqref{eq: inverse Cartan} follows from \Cref{lemma: peripheral asymmetry} and \Cref{lemma: compact Cartan}, applied to $u=b_1\gamma$ and $u^{-1}=\gamma^{-1}b_1^{-1}$.
\end{proof}

Let $\fraku$ be the Lie algebra of $\mathsf{U}$. Then $\fraku$ is nilpotent and $\exp:\fraku\to\mathsf{U}$ is a diffeomorphism. We denote its inverse by $\log$.

For each $\alpha\in\theta$, let $\omega_\alpha$ denote the corresponding fundamental weight. By \cite[Proposition~2.3(5)]{canary2025patterson}, there exist a positive integer $m_\alpha$ and a strictly positive rational function $R_\alpha:\fraku\to(0,\infty)$ such that
\[e^{\omega_\alpha(\mu(\exp Y))}\asymp R_\alpha(Y)^{1/m_\alpha} \quad \text{for all } Y\in\fraku~.\]
Write $\psi=\sum_{\alpha\in\theta}c_\alpha\omega_\alpha$ with $c_\alpha\in\Rb$. Following the proof of \cite[Proposition~5.2]{kim-oh.globalshadow}, we have
\begin{equation}\label{eq: rational}
    R_\psi(Y):=\prod_{\alpha\in\theta}R_\alpha(Y)^{c_\alpha/m_\alpha}\asymp\exp\bigl(\psi(\mu(\exp Y))\bigr).
\end{equation}
Since each $R_\alpha$ is strictly positive, we write \[R_\alpha=\frac{f_\alpha}{g_\alpha}\] with $f_\alpha,g_\alpha$ strictly positive polynomials. For $T\geqslant 0$, we denote \[\Sc(T)=\{Y\in\fraku:R_\psi(Y)\leqslant T\}~,\] which is a compact set by \cite[Proposition~5.2]{kim-oh.globalshadow}.

\begin{lemma}\label{lemma: rational estimates}
    There exists $C\geqslant1$ such that for all $X,Y\in\fraku$,
    \begin{equation}\label{eq: multiplication estimate}
        R_\psi\bigl(\log(\exp X\exp Y)\bigr)\leqslant C\max\{R_\psi(X),R_\psi(Y)\}~,
    \end{equation}
    \begin{equation}\label{eq: inverse estimate}
        R_\psi(-Y)\leqslant C R_\psi(Y)~.
    \end{equation}
\end{lemma}

\begin{proof}
    The two inequalities follow from \Cref{lemma: group maximal} and \eqref{eq: rational}.
\end{proof}

\section{Quasi-ultrametric property of the rational function}\label{section: maximal norm}

We keep the notation as in Section~\ref{section: unipotent subgroups}. In this section, we show that $R_\psi$ is quasi-ultrametric in the following sense.

\begin{proposition}\label{proposition: maximal norm}
    There exists a constant $C\geqslant1$ such that for any $X,Y\in\fraku$, \[R_\psi(X+Y)\leqslant C\max\{R_\psi(X),R_\psi(Y)\}~.\]
\end{proposition}

We first show the following fact for nilpotent Lie algebras.

\begin{lemma}\label{lemma: exponential addition}
    There exists $k\in\Nb$ and $a_1,\dots,a_k,b_1,\dots,b_k\in \Rb$ such that for any $X,Y\in\fraku$, \[\exp(X+Y)=\exp(a_1X)\exp(b_1Y) \dots \exp(a_kX)\exp(b_kY)~.\]
\end{lemma}

\begin{proof}
    Since $\fraku$ is nilpotent, there exists $s\in\Nb$ such that $[n_1,[n_2,\dots,[n_s,n_{s+1}]\dots]]=0$ for any $n_1,\dots,n_{s+1}\in\fraku$. Let $\frakn_s$ be the free nilpotent real Lie algebra on two generators $A,B$ of nilpotence class $s$, that is, the quotient of the free real Lie algebra generated by $A,B$ by the ideal generated by all brackets of length $s+1$ in $A$ and $B$. Let $N_s$ be the connected simply connected Lie group with Lie algebra $\frakn_s$. The subgroup of $N_s$ generated by $\exp(\Rb A)$ and $\exp(\Rb B)$ is a connected immersed Lie subgroup (see for instance \cite{bourbaki2007groupes}). Its Lie algebra contains $A,B$ and hence contains $A+B$. Then $\exp(A+B)$ is contained in this subgroup.  In particular, there exists $k\in \Nb$ and  $a_1,\dots,a_k,b_1,\dots,b_k\in \Rb$ such that \[\exp(A+B)=\exp(a_1A)\exp(b_1B)\dots \exp(a_kA)\exp(b_kB)~.\]

    For any $X,Y\in\fraku$, there is a unique Lie homomorphism $\phi:\frakn_s \to \fraku$ such that $\phi(A) = X$ and $\phi(B) = Y$. Since $N_s$ is simply connected, $\phi$ integrates to a group homomorphism $\Phi:N_s\to\mathsf{U}$ such that $\Phi(\exp Z)=\exp(\phi(Z))$. In particular, \[\exp(X+Y)=\exp(a_1X)\exp(b_1Y) \dots \exp(a_kX)\exp(b_kY)~.\]
\end{proof}

\begin{lemma}\label{lemma: scalar control}
    For any $t_0>0$, there exists $C\geqslant1$ such that for any $Y\in\fraku$ and $t\in[-t_0,t_0]$, \[R_\psi(tY)\leqslant C R_\psi(Y)~.\]
\end{lemma}

\begin{proof}
    By \eqref{eq: inverse estimate}, it suffices to show the inequality for $t\in[0,t_0]$. Since $R_\psi$ is a fixed product of real powers of positive rational functions, there exists a constant $M\in \Nb$ such that the number of monotonicity intervals of $t\mapsto R_\psi(tY)$ is at most $M$ for any $Y\in \fraku$. Actually, by \eqref{eq: rational} and direct computation, we have
    \[\frac{d}{dt}\log R_\psi(tY) = \sum_{\alpha\in\theta}\frac{c_\alpha}{m_\alpha} \left(\frac{\frac{d}{dt}f_\alpha(tY)}{f_\alpha(tY)} - \frac{\frac{d}{dt}g_\alpha(tY)}{g_\alpha(tY)}\right)~.\]
    Since $f_\alpha,g_\alpha$ are strictly positive for each $\alpha\in\theta$, then \[\left(\prod_{\alpha\in\theta} f_\alpha(tY)g_\alpha(tY)\right)\left(\frac{d}{dt}\log R_\psi(tY)\right)\] has the same sign as $\frac{d}{dt}\log R_\psi(tY)$, which is a polynomial whose degree is independent of $Y$. Therefore the number of monotonicity intervals of $t\mapsto R_\psi(tY)$ is uniformly bounded for any $Y\in \fraku$. 

    Then for any $T\geqslant 0$ and $Y\in \fraku$, $\{t\in\Rb:R_\psi(tY)> T\}$ has at most $M$ connected components.

    We assume that $t_0 \geqslant 1$ is an integer. Note that $\exp(nX) = \exp(X)^n$ for any $n\in \Zb$. By \eqref{eq: multiplication estimate}, there is a constant $C_0\geqslant1$ such that \[R_\psi(jt_0Y)\leqslant C_0R_\psi(Y)\quad \text{for any } 1\leqslant j \leqslant M+2~.\] Then at lest one of the $M+1$ intervals $\{[jt_0,(j+1)t_0]: 1\leqslant j \leqslant M+1\}$ has no intersection with $\{t\in\Rb:R_\psi(tY)\geqslant C_0 R_\psi(Y)\}$. We assume $j$ is such that \[R_\psi(tY)\leqslant C_0R_\psi(Y) \quad \text{for any } t\in[jt_0,(j+1)t_0]~.\] Let $C\geqslant1$ be a constant for which \eqref{eq: multiplication estimate} holds. For any $0\leqslant t\leqslant t_0$,
    \begin{align*}
        R_\psi(tY) &\leqslant C\max\{R_\psi((jt_0+t)Y),R_\psi(-jt_0Y)\}\\
        &\leqslant C\max\{C_0R_\psi(Y),CC_0R_\psi(Y)\}\\
        &\leqslant C^2C_0R_\psi(Y)~,
    \end{align*}
    which completes the proof.
\end{proof}

Now we are ready to prove \Cref{proposition: maximal norm}.

\begin{proof}[Proof of \Cref{proposition: maximal norm}]
    Let $t_0=\max\{1,\abs{a_i},\abs{b_i}:1\leqslant i\leqslant k\}$, where $a_i,b_i$ are given by \Cref{lemma: exponential addition}. Let $C\geqslant 0$ be a constant such that \Cref{lemma: scalar control} and \Cref{lemma: rational estimates} hold, then we have for each $1\leqslant i\leqslant k$, \[R_\psi(a_iX)\leqslant CR_\psi(X)~\quad \text{and} \quad R_\psi(b_iY)\leqslant CR_\psi(Y)~.\] Applying \eqref{eq: multiplication estimate} on \[\exp(X+Y)=\exp(a_1X)\exp(b_1Y) \dots \exp(a_kX)\exp(b_kY)\] for $2k-1$ times gives \[R_\psi(X+Y) \leqslant C^{2k-1} \max_{1\leqslant i\leqslant k} \{R_\psi(a_iX),R_\psi(b_iY)\} \leqslant C^{2k}\max\{R_\psi(X),R_\psi(Y)\},\] which completes the proof.
\end{proof}

\section{Volume growth}\label{section: volume}

We now prove \Cref{proposition: peripheral volume}. Recall that \[\Sc(T)=\{Y\in\fraku:R_\psi(Y)\leqslant T\}~.\] Let $d=\dim\fraku$ and choose a basis of $\fraku$ in which $\ell$ is standard Lebesgue measure. We denote by $\det$ the determinant with respect to this basis.

\begin{lemma}\label{lemma: parallelepiped comparison}
    There exists a constant $C\geqslant1$ such that the following holds. For any sufficiently large $T$, let $Y_1',\dots,Y_d'\in\Sc(T)$ be such that 
    \[\abs{\det(Y_1',\dots,Y_d')}=\max_{Y_1,\dots,Y_d\in\Sc(T)}\abs{\det(Y_1,\dots,Y_d)}~.\]
    Then \[\Sc(T)\subset\left\{\sum_{i=1}^d t_iY_i':\abs{t_i}\leqslant1\right\}\subset\Sc(CT)~.\]
\end{lemma}

\begin{proof}
    Since $\Sc(T)$ is compact and contains a neighborhood of $0$ for sufficiently large $T$, the maximum exists and is positive. Thus $Y_1',\dots,Y_d'$ form a basis of $\fraku$. For any $Y\in\Sc(T)$, write $Y=\sum_{i=1}^d t_iY_i'$. By direct computation,
    \[\abs{t_i}=\frac{\abs{\det(Y_1',\dots,Y_{i-1}',Y,Y_{i+1}',\dots,Y_d')}}{\abs{\det(Y_1',\dots,Y_d')}}\leqslant1~.\] This proves the first inclusion.

    Let $C_0\geqslant1$ be the constant in \Cref{proposition: maximal norm}, and let $C_1\geqslant1$ be the constant in \Cref{lemma: scalar control} for $t_0=1$. For any $\abs{t_i}\leqslant1$, \Cref{proposition: maximal norm} gives \[R_\psi\left(\sum_{i=1}^d t_iY_i'\right)\leqslant C_0^{d-1}\max_{1\leqslant i\leqslant d}R_\psi(t_iY_i')\leqslant C_0^{d-1}C_1T~.\] Set $C=C_0^{d-1}C_1$, which completes the proof of the second inclusion.
\end{proof}

Note that $\left\{\sum_{i=1}^d t_iY_i':\abs{t_i}\leqslant1\right\}$ has volume $2^d\abs{\det(Y_1',\dots,Y_d')}$. It is immediate from \Cref{lemma: parallelepiped comparison} that

\begin{corollary}\label{corollary: comparison to parallelepiped}
    Let $C$ be the constant in \Cref{lemma: parallelepiped comparison}. For any sufficiently large $T$,
    \[2^d\max_{Y_1,\dots,Y_d\in\Sc(T/C)}\abs{\det(Y_1,\dots,Y_d)} \leqslant\ell(\Sc(T)) \leqslant2^d\max_{Y_1,\dots,Y_d\in\Sc(T)}\abs{\det(Y_1,\dots,Y_d)}~.\]
\end{corollary}

Following from the corollary, to complete the proof of \Cref{proposition: peripheral volume}, it remains to show

\begin{proposition}\label{proposition: determinant growth}
    There exists $r>0$ such that \[\max_{Y_1,\dots,Y_d\in\Sc(T)}|\det(Y_1,\dots,Y_d)|\asymp T^r~.\]
\end{proposition}

\begin{proof}
    Recall that $\Sc(T)$ is compact and contains a neighborhood of $0$ for sufficiently large $T$. Thus the maximum exists and is positive for sufficiently large $T$. We also recall that \[R_\psi(Y)=\prod_{\alpha\in\theta}\left(\frac{f_\alpha(Y)}{g_\alpha(Y)}\right)^{c_\alpha/m_\alpha}~,\] where $f_\alpha$ and $g_\alpha$ are strictly positive polynomials.

    Using the fixed basis of $\fraku$, identify a tuple $(Y_1,\dots,Y_d)$ with its $d^2$ real coordinates $(a_1,\dots,a_{d^2})$. We regard
    \begin{equation}\label{eq: resolution family}
        f_\alpha(Y_j),\quad g_\alpha(Y_j)\quad(\alpha\in\theta,\ 1\leqslant j\leqslant d),\qquad \det(Y_1,\dots,Y_d)
    \end{equation}
    as nonzero polynomials in these coordinates.

\noindent {\bf Step 1. Resolution of the polynomials.}
    We apply the resolution argument in \cite[Theorem~5.3]{kim-oh.globalshadow} simultaneously to these polynomials.

    Embed $\Rb^{d^2}$ into $\Pb(\Rb^{d^2+1})$ as the affine chart via $(a_1,\dots,a_{d^2})\mapsto[1:a_1:\dots:a_{d^2}]$. Suppose that $\max_i\abs{a_i}\geqslant1$ and choose $k$ such that $\abs{a_k}=\max_i\abs{a_i}$. Then in homogeneous coordinates we have \[[1:a_1:\dots:a_{d^2}]=[t:w_1:\dots:w_{k-1}:1:w_{k+1}:\dots:w_{d^2}]~,\] where $t=1/a_k$ and $w_i=a_i/a_k$ for $i\ne k$. Thus $0<\abs{t}\leqslant1$ and $\abs{w_i}\leqslant1$.

    The $d^2$ choices of $k$ give $d^2$ projective charts. In each chart, the corresponding region is represented by the subset of $ [-1,1]^{d^2+1}$ with $t\ne 0$, and the hyperplane at infinity is given by $t=0$. These regions cover $\{(Y_1,\dots,Y_d)\in \fraku^d : \max_i\abs{a_i}\geqslant1\}$. Up to permutation of the coordinates, it suffices to consider the case $k=1$.

    Write $w=(w_2,\dots,w_{d^2})$. For each polynomial $h$ in \eqref{eq: resolution family}, we have for any $t\ne 0$,
    \[h(a_1,a_2,\dots, a_{d^2}) = h(t^{-1},w_2t^{-1},\dots,w_{d^2}t^{-1})=\frac{1}{t^{\deg h}} \widetilde h(t,w)~,\] where $\widetilde h$ is a polynomial in variables $(t,w) \in [-1,1]^{d^2}$.

    Let $\mathcal Z\subset\Rb^{d^2}$ be the union of the hyperplane $t=0$ and the zero loci of the polynomials $\widetilde h$ for all $h$ in \eqref{eq: resolution family}.
    
    For each $p\in[-1,1]^{d^2}$, we apply \cite[Theorem~6.4]{canary2025patterson} to $t\prod_h\widetilde h$ in local coordinates centered at $p$. We obtain a neighborhood $V_p$ of $p$, a real analytic manifold $M_p$, and a proper real analytic map $\Phi_p:M_p\to V_p$ such that the restriction \[\Phi_p:M_p\setminus\Phi_p^{-1}(\mathcal Z)\longrightarrow V_p\setminus\mathcal Z\] is a real analytic diffeomorphism. By the argument of \cite[Lemma~6.7(1)]{canary2025patterson}, for every $q\in M_p$, there is an neighborhood $W_q\subset M_p$ of $q$ with local coordinates $x_1,\dots,x_{d^2}$ centered at $q$ such that \[W_q\cap\Phi_p^{-1}(\mathcal Z)=\{x\in W_q:x_1\cdots x_{k_q}=0\}\] for some $0\leqslant k_q\leqslant d^2$ and for each $h$ in \eqref{eq: resolution family}, there exists $a_{q,h,i}\in\Zb$ and a nowhere vanishing real analytic function $u_{q,h}$ that is bounded above and below away from $0$ on $W_q$ such that
    \begin{equation}\label{eq: resolution}
        h\circ\Phi_p(x)=u_{q,h}(x)\prod_{i=1}^{k_q}x_i^{a_{q,h,i}}
        \quad\text{for all }x\in W_q\text{ with }x_1\cdots x_{k_q}\ne0~.
    \end{equation}

\noindent {\bf Step 2. Estimates on coordinate boxes.}
    Up to shrinking each $V_p$, we may assume that $V_p$ is precompact and that $\Phi_p$ is defined and proper on a neighborhood of $\overline{V_p}$. Since $[-1,1]^{d^2}$ is compact, there is a finitely collection of such $V_p$ that cover $[-1,1]^{d^2}$. For each such $p$, the compact set $\Phi_p^{-1}(\overline{V_p})$ is covered by the interiors of finitely many coordinate boxes $B_q\subset W_q$ centered at $q\in \Phi_p^{-1}(\overline{V_p})$. Here coordinate box refers to a product of $d^2$ many bounded closed intervals. We apply this construction for each $1\leqslant k \leqslant d^2$, then there are only finitely many such coordinate boxes. Up to rescaling their coordinates, denote them by \[B_j=[-1,1]^{d^2},\quad \text{for all }1\leqslant j\leqslant N~,\] and up to permutation on the coordinates, we have \[B_j\cap\Phi_p^{-1}(\mathcal Z)=\{x\in B_j:x_1\cdots x_{k_j}=0\}\] for some $0\leqslant k_j\leqslant d^2$.

    We fix a box $B_j$ centered at $q$ and set $z_i=\abs{x_i}$ for $1\leqslant i\leqslant k_j$. For $x\in B_j$ with $x_1\cdots x_{k_j}\ne0$, write $(Y_1(x),\dots,Y_d(x))$ for the tuple with projective coordinates $\Phi_p(x)$. This tuple is well defined since $t\ne0$ at $\Phi_p(x)$.

    For each $1\leqslant m\leqslant d$ and each $1\leqslant i\leqslant k_j$, we set \[p_{mi}=\sum_{\alpha\in\theta}\frac{c_\alpha}{m_\alpha} \bigl(a_{q,f_\alpha(Y_m),i}-a_{q,g_\alpha(Y_m),i}\bigr)~, \quad \text{for each }1\leqslant m\leqslant d \quad \text{and} \quad b_i=a_{q,\det,i}~,\]
    where $a_{q,h,i}$ is the exponent of $x_i$ in \eqref{eq: resolution} for the polynomial $h$ in \eqref{eq: resolution family}. Then by \eqref{eq: rational} and \eqref{eq: resolution}, there exists a constant $A\geqslant 1$ such that
    \begin{equation}\label{eq: resolution R}
        A^{-1}\prod_{i=1}^{k_j}z_i^{p_{mi}}\leqslant R_\psi(Y_m(x))\leqslant A\prod_{i=1}^{k_j}z_i^{p_{mi}}
    \quad \text{for each }1\leqslant m\leqslant d
    \end{equation}
    and
    \begin{equation}\label{eq: resolution determinant}
        A^{-1}\prod_{i=1}^{k_j}z_i^{b_i}\leqslant\abs{\det(Y_1(x),\dots,Y_d(x))}\leqslant A\prod_{i=1}^{k_j}z_i^{b_i}.
    \end{equation}
    Here the constant $A$ depends on the upper and low bound of the functions $\abs{u_{q,h}}$ on each box. Since there are finitely many boxes and functions, we may choose a uniform $A$ for all boxes.

    For each $B_j$, define $r_j$ to be the supremum of the set \[\left\{\sum_{i=1}^{k_j}b_i y_i: y_i\leqslant0\ \text{ for each }1\leqslant i\leqslant k_j \text{ and } \sum_{i=1}^{k_j}p_{mi}y_i\leqslant1\ \text{ for each }1\leqslant m\leqslant d\right\}~.\] It is clear that $r_j \geqslant 0$ by taking $y_1 = \dots = y_{k_j} = 0$ in this set.

We fix $T>1$ and $B_j$ and set $z_i=T^{y_i}$, then
\begin{equation}\label{eq: monomial maximum}
    \sup_{\substack{0<z_i\leqslant1\\ \prod_i z_i^{p_{mi}} \leqslant T\ ,\ 1\leqslant m\leqslant d}}\prod_{i=1}^{k_j}z_i^{b_i}=T^{r_j}.
\end{equation}

\noindent {\bf Step 3. Global estimates.}
For every tuple $(z_1,\dots,z_{k_j})$ such that $0<z_i\leqslant1$ and $\prod_i z_i^{p_{mi}} \leqslant T$ for each $1\leqslant m\leqslant d$, the point $x=(z_1,\dots,z_{k_j},0,\dots,0)$ is contained in $B_j$. By \eqref{eq: resolution R}, we have $R_\psi(Y_m(x))\leqslant AT$ for every $1\leqslant m\leqslant d$. Then by \eqref{eq: resolution determinant},
\[A^{-1}\prod_{i=1}^{k_j}z_i^{b_i}\leqslant\abs{\det(Y_1(x),\dots,Y_d(x))}\leqslant\max_{Y_1,\dots,Y_d\in\Sc(AT)}\abs{\det(Y_1,\dots,Y_d)}~.\] Taking the supremum over $(z_1,\dots,z_{k_j})$ and applying \eqref{eq: monomial maximum}, we obtain
\[A^{-1}T^{r_j}\leqslant\max_{Y_1,\dots,Y_d\in\Sc(AT)}\abs{\det(Y_1,\dots,Y_d)}~.\]
Replace $T$ by $T/A$ and take maximum among all the coordinate boxes, we have
\begin{equation}\label{eq: determinant lower}
    A^{-(1+r)}T^r = A^{-1}\max_{1\leqslant j\leqslant N}(T/A)^{r_j} \leqslant\max_{Y_1,\dots,Y_d\in\Sc(T)}\abs{\det(Y_1,\dots,Y_d)}~,
\end{equation}
where $r= \max_{1\leqslant j\leqslant N} r_j$.

We then prove the other direction. If $(Y_1,\dots,Y_d)\in\Sc(T)^d$ is such that $\max_i\abs{a_i}\leqslant1$, then $\abs{\det(Y_1,\dots,Y_d)}$ is uniformly bounded by $d!$. Otherwise, choose $k$ such that $\abs{a_k}=\max_i\abs{a_i}$. In the corresponding chart, the tuple is represented by a point $(t,w)\in[-1,1]^{d^2}\setminus\mathcal Z$, since $t\ne 0$, the determinant is nonzero, and all $f_\alpha$ and $g_\alpha$ are strictly positive. Choose $V_p$ containing $(t,w)$. Its lift under $\Phi_p$ lies in some box $B_j$ and such that $x_1\cdots x_{k_j}\ne 0$. By \eqref{eq: resolution R},
\[\prod_{i=1}^{k_j}z_i^{p_{mi}}\leqslant A R_\psi(Y_m)\leqslant AT
    \quad \text{for each }1\leqslant m\leqslant d~.\]
Then by applying \eqref{eq: monomial maximum} and replacing $T$ by $AT$, we have
\[\abs{\det(Y_1,\dots,Y_d)}\leqslant A\prod_{i=1}^{k_j}z_i^{b_i}\leqslant A(AT)^{r_j} \leqslant A^{r+1} T^r~.\]
Hence \[\max_{Y_1,\dots,Y_d\in\Sc(T)}\abs{\det(Y_1,\dots,Y_d)} \leqslant A^{r+1} T^r~.\]
In particular $r>0$ by \cite[Proposition~5.2]{kim-oh.globalshadow}.

\end{proof}

\bibliographystyle{alpha}
\bibliography{reference.bib}

\end{document}